\documentclass[11pt,dvipdfmx]{article}
\usepackage[a4paper,margin=28mm]{geometry}
\usepackage[T1]{fontenc}
\usepackage{lmodern,amsmath,amssymb,amsthm,mathtools}
\usepackage{xcolor}
\definecolor{paperlink}{RGB}{0,0,114}
\usepackage[colorlinks=true,linkcolor=paperlink,citecolor=paperlink,urlcolor=paperlink]{hyperref}

\usepackage[initials]{amsrefs}
\numberwithin{equation}{section}
\newcommand{\theoremname}{Theorem}
\newtheorem{theorem}{\theoremname}[section]
\newcommand{\lemmaname}{Lemma}
\newtheorem{lemma}[theorem]{\lemmaname}
\newcommand{\propositionname}{Proposition}
\newtheorem{proposition}[theorem]{\propositionname}
\newtheorem{corollary}[theorem]{Corollary}
\theoremstyle{remark}
\newtheorem{remark}[theorem]{Remark}

\newcommand{\R}{\mathbb R}

\newcommand{\norm}[1]{\lVert #1\rVert}
\newcommand{\B}{\mathcal B}
\DeclareMathOperator{\dist}{dist}
\title{Nonexistence of boundary blow-up 
for nonnegative type~I solutions 
of a semilinear heat equation}
\author{Yohei Fujishima and Kazuhiro Ishige}
\date{}
\begin{document}
\maketitle
\begin{abstract}
We consider nonnegative solutions of a semilinear heat equation with homogeneous Dirichlet boundary conditions on a possibly unbounded, uniformly $C^2$ domain. For every $p>1$, we exclude boundary blow-up for type~I solutions without assuming convexity. If the bounded initial datum also belongs to~$L^q$ for some~$1\le q<\infty$, the blow-up set is a compact subset of the domain. To exclude boundary blow-up, we first use a Liouville-type theorem for type~I ancient solutions in a half-space to obtain uniform decay of the rescaled gradient in a boundary layer at the parabolic scale. We then rescale the solution about a time just before blow-up. The gradient decay allows us to apply a criterion for locating blow-up points in the resulting small-diffusion problem.
\end{abstract}

\bigskip 

\noindent Addresses:

\smallskip
\noindent Y.\,F.:  Department of Mathematical and Systems Engineering, Faculty of Engineering,\\
 Shizuoka University, 3-5-1 Johoku, Hamamatsu, Shizuoka 432-8561, Japan\\
\noindent
E-mail: {\tt fujishima@shizuoka.ac.jp}\\

\smallskip
\noindent 
K. I.: Graduate School of Mathematical Sciences, The University of Tokyo,\\ 
3-8-1 Komaba, Meguro-ku, Tokyo 153-8914, Japan\\
\noindent 
E-mail: {\tt ishige@ms.u-tokyo.ac.jp}\\

\newpage

\section{Introduction}\label{Section:1}

We consider the following semilinear heat equation with homogeneous Dirichlet boundary conditions:
\begin{equation}
  \label{eq:1.1}
  \begin{cases}
    \partial_t u=\Delta u+u^p, & x\in\Omega,\, t>0,\\
    u=0, & x\in\partial\Omega,\, t>0,\\
    u(x,0)=u_0(x)\ge0, & x\in\Omega.
  \end{cases}
\end{equation}
Here $\Omega\subset\R^N$ is a possibly unbounded, uniformly $C^2$ domain with $N\ge1$, and $p>1$. For each nonnegative~$u_0\in L^\infty(\Omega)$, problem~\eqref{eq:1.1} has a unique classical solution~$u\in L^\infty(\Omega\times(0,\tau))$ for sufficiently small~$\tau>0$. Let~$T$ denote the maximal existence time of~$u$, defined as the supremum of all~$\tau>0$ for which~$u$ exists and is bounded on~$\Omega\times(0,\tau)$. If~$T<\infty$, then
\begin{equation*}
  \lim_{t\uparrow T}\,\norm{u(t)}_{L^\infty(\Omega)}=\infty.
\end{equation*}
In this case, we say that~$u$ blows up in finite time and call~$T$ its blow-up time. The blow-up is said to be of \textit{type~I} if
\begin{equation}\label{eq:1.2}
\limsup_{t\uparrow T}\,(T-t)^{\frac1{p-1}}\norm{u(t)}_{L^\infty(\Omega)}<\infty,
\end{equation}
and of \textit{ODE type} if
\[
\limsup_{t\uparrow T}\,(T-t)^\frac{1}{p-1}\|u(t)\|_{L^\infty(\Omega)} = \kappa
:= \left(\frac{1}{p-1}\right)^\frac1{p-1}.
\]
In the latter case, the blow-up rate is that of the solution~$\zeta(t)=\kappa(T-t)^{-1/(p-1)}$ of the ordinary differential equation~$\partial_t\zeta=\zeta^p$.
To describe where blow-up occurs, we define the blow-up set by
\[
 \B(u)=\{a\in\overline\Omega\colon\ \mbox{there exists}\ \Omega \times (0,T)\ni (x_j,t_j)\to(a,T) \ \mbox{such that}\
 u(x_j,t_j)\to\infty\}.
\]
If this set meets~$\partial\Omega$, that is, if~$\B(u)\cap\partial\Omega\ne\varnothing$, we say that \textit{boundary blow-up} occurs. In this paper, we exclude this possibility on uniformly $C^2$ domains under the type~I estimate alone, extending our earlier result in~\cite{FI2014}.

The exclusion of boundary blow-up has been studied under assumptions on both the geometry of the domain and the blow-up rate. Friedman--McLeod showed that, on a bounded convex $C^2$ domain, the blow-up set is relatively compact in $\Omega$ for every $p>1$ under suitable assumptions on the nonnegative initial data \cite{FriedM1985}*{Theorem 3.3 and Corollary 3.4}. For bounded smooth domains, the second author and Mizoguchi excluded boundary blow-up for type~I solutions in the Sobolev subcritical and critical range $(N-2)p\le N+2$, without assuming convexity \cite{IshigM2003}*{Corollary 1.1}.
In related work on type~I solutions, the authors established the following criterion for excluding boundary blow-up without imposing any further restriction on~$p$ or assuming that~$\Omega$ is convex.

\begin{proposition}[{\cite{FI2014}*{Theorems 1.2 and 1.3}}]\label{Proposition:1.1}
Let~$u$ be a solution of~\eqref{eq:1.1} with finite blow-up time~$T$.
\begin{itemize}
\item[$\mathrm{(i)}$] If the blow-up is of type~I and
\begin{equation*}
 \lim_{t\uparrow T}\,(T-t)^{\frac1{p-1}+\frac12}
       \norm{\nabla u(t)}_{L^\infty(\Omega)}=0,
\end{equation*}
then the blow-up is of ODE type.
\item[$\mathrm{(ii)}$] If~$\Omega$ is a bounded, uniformly $C^2$ domain and the blow-up is of ODE type, then~$\B(u)\cap\partial\Omega=\varnothing$.
\end{itemize}
\end{proposition}

The authors also excluded boundary blow-up for radially symmetric solutions on annular domains~\cite{FI2014}*{Corollary 1.1}. Their approach uses a rescaling near the blow-up time and a criterion for locating blow-up points when the diffusion coefficient is small~\cite{FI2014}*{Proposition 2.1}.

On uniformly $C^2$ domains, we use the type~I bound alone to derive a local version of the global gradient estimate in Proposition~\ref{Proposition:1.1}(i). This estimate in parabolic cylinders near the boundary suffices to exclude boundary blow-up for every~$p>1$.

\begin{theorem}\label{Theorem:1.2}
Let $\Omega\subset\R^N$ be a uniformly $C^2$ domain, let $p>1$, and let $u\ge0$ be a solution of~\eqref{eq:1.1} with bounded initial datum~$u_0$. Suppose that~$u$ blows up at a finite time~$T$ and satisfies the type~I estimate~\eqref{eq:1.2}. Then~$\B(u)\cap\partial\Omega=\varnothing$. Moreover, if~$\partial\Omega\ne\varnothing$, then for every fixed~$R>0$,
\begin{equation}\label{eq:1.3}
 \lim_{t\uparrow T}\,(T-t)^{\frac1{p-1}+\frac12}
 \sup_{\dist(x,\partial\Omega)\le R\sqrt{T-t}}|\nabla u(x,t)|=0.
\end{equation}
\end{theorem}

Combining Theorem~\ref{Theorem:1.2} with~\cite{FI2014}*{Theorem 1.1}, we obtain the following corollary.

\begin{corollary}\label{Corollary:1.3}
Assume the hypotheses of Theorem~$\mathrm{\ref{Theorem:1.2}}$. If~$u_0\in L^q(\Omega)$ for some~$1\le q<\infty$, then~$\B(u)\Subset\Omega$.
\end{corollary}

\begin{remark}\label{Remark:1.4}
$\mathrm{(i)}$ The type~I assumption in Theorem~\ref{Theorem:1.2} is essential. For~$N\ge7$ and~$p=(N+1)/(N-3)$, del Pino, Musso, and Wei~\cite{DPMW2021}*{Theorem~1} constructed a positive solution of~\eqref{eq:1.1} with type~II blow-up along a boundary circle of a smooth bounded domain.
\smallskip 
\newline 
$\mathrm{(ii)}$ Type~I blow-up need not be of ODE type even when~$\B(u)\Subset\Omega$. Let~$\Omega=B_R(0)$, $N\ge3$, and~$p_\mathrm{S}<p<p_\mathrm{JL}$, where~$p_\mathrm{S}$ and~$p_\mathrm{JL}$ are the Sobolev and Joseph--Lundgren exponents. Matano and Merle~\cite{MatanM2011} give a nonnegative radial threshold solution~$u$ with type~I blow-up at a finite time~$T$ and blow-up set~$\B(u)=\{0\}$. At the origin, $u$ has a bounded positive nonconstant profile~$\varphi$ such that
\begin{equation*}
 \lim_{t\uparrow T}\,(T-t)^{\frac1{p-1}}u(\sqrt{T-t}\,y,t)=\varphi(y)
 \quad\text{locally uniformly in }\R^N,\qquad \sup_{\R^N}\varphi>\kappa.
\end{equation*}
Consequently,
\begin{equation*}
 \liminf_{t\uparrow T}\,(T-t)^{\frac1{p-1}}\norm{u(t)}_{L^\infty(\Omega)}
 \ge \norm{\varphi}_{L^\infty(\R^N)}>\kappa.
\end{equation*}
See~\cite{MatanM2011}*{(1.8)--(1.9), Threshold behavior (i)--(ii) on p.~720, Remark~1.3, and Proposition~1.8(i)} for the threshold solution and its profile.
In particular, although the type~I bound alone yields~\eqref{eq:1.3} in parabolic cylinders near the boundary, this threshold solution violates the global gradient estimate in Proposition~\ref{Proposition:1.1}(i).
% which would imply ODE type blow-up.
\end{remark}

\paragraph{Proof strategy.}
In the proof of Theorem~1.3 in~\cite{FI2014}, the authors used the ODE-type blow-up rate of~$u$ and a Liouville-type argument to obtain a global gradient estimate for a radial supersolution on an annulus containing~$\Omega$ (see~\cite{FI2014}*{Lemma 4.1 and (4.6)--(4.11)}). This allowed them to exclude boundary blow-up by their small-diffusion criterion~\cite{FI2014}*{Proposition 2.1}.
To apply the same criterion under the type~I bound alone, it suffices to estimate the gradient of~$u$ near the boundary. Indeed, when we rescale just before the blow-up time, \eqref{eq:1.3} gives the required bound on the rescaled initial data near~$\partial\Omega$.

Since~\eqref{eq:1.3} concerns only a neighborhood of the boundary, rescaling reduces its proof to a Liouville-type theorem in a half-space. For bounded nonnegative solutions on~$\mathbb{R}^N_+\times\R$, Quittner~\cite{Q2021} proved such a theorem when~$N\le3$ or when~$N\ge4$ and~$1<p<(N+1)/(N-3)$. Quittner--Souplet~\cite{QS2025} treat more general nonlinearities under an elliptic nonexistence assumption (see also Dupaigne--Sirakov--Souplet~\cite{DSS2022} for the elliptic equation). For the nonnegative type~I ancient solutions arising here, our half-space theorem holds for every~$p>1$ (Theorem~\ref{Theorem:2.3}). To prove it, we first use monotonicity in the normal direction~\cite{PQS2007} to rule out nontrivial backward self-similar solutions. An energy argument in self-similar variables then shows that every nonnegative type~I ancient solution vanishes identically.

\paragraph{Organization of the paper.}
In Section~\ref{Section:2}, we use the known monotonicity in the normal direction to exclude nontrivial backward self-similar solutions in the nonnegative type~I class and prove the Liouville-type result for type~I ancient solutions in a half-space stated in Theorem~\ref{Theorem:2.3}. In Section~\ref{Section:3}, we apply this theorem to derive the boundary estimate~\eqref{eq:1.3}, reduce~\eqref{eq:1.1} to a problem with small diffusion, and use the argument of~\cite{FI2014} to prove the main result.

\section{A Liouville-type theorem in a half-space}\label{Section:2}

In this section, we show that every nonnegative type~I ancient solution in the half-space~$\mathbb{R}^N_+=\{x\in\mathbb{R}^N\colon x_N>0\}$ vanishes identically for every~$p>1$. Here, an ancient solution is a solution defined for all times in~$(-\infty,0)$. We first rule out nontrivial backward self-similar solutions with bounded nonnegative profiles. We then use the limits of the energy in self-similar variables as~$s\to\pm\infty$ to extend this conclusion to all nonnegative type~I ancient solutions.
Throughout this section, $C$ denotes a positive constant that may change from line to line.

For positive bounded ancient solutions in a half-space, Pol\'a\v cik--Quittner--Souplet proved monotonicity in the $x_N$ direction (see~\cite{PQS2007}*{Theorem 2.4(c1)} and the paragraph immediately following it). Since a type~I ancient solution is uniformly bounded on~$\mathbb{R}^N_+\times(-\infty,t_0)$ for each~$t_0<0$, we can apply their result directly to obtain the following lemma.

\begin{lemma}
\label{Lemma:2.1}
Let~$U\geq0$ be a classical solution of
\begin{equation}\label{eq:2.1}
\begin{cases}
  \partial_t U=\Delta U+U^p &\mbox{in }\mathbb{R}^N_+\times(-\infty,0),\\
  U=0 &\mbox{on }\partial\mathbb{R}^N_+\times(-\infty,0). 
\end{cases}
\end{equation}
Suppose that there exists a constant~$M>0$ such that
\begin{equation}\label{eq:2.2}
 \|U(t)\|_{L^\infty(\mathbb{R}^N_+)}\leq M(-t)^{-\frac1{p-1}}
\end{equation}
for all~$t<0$. Then~$\partial_{x_N}U\geq0$ in~$\mathbb{R}^N_+\times(-\infty,0)$.
\end{lemma}

We write a backward self-similar solution of~\eqref{eq:2.1} in the form
\begin{equation}
  \label{eq:2.3}
  U(x,t)=(-t)^{-\frac1{p-1}}f(y),
  \qquad
  y = \frac{x}{\sqrt{-t}},
  \qquad
  t<0,
\end{equation}
where~$f$ is called the profile of the backward self-similar solution. A direct computation shows that~$U$ in~\eqref{eq:2.3} solves~\eqref{eq:2.1} if and only if~$f$ satisfies
\begin{equation*}
  \Delta f-\frac12 y\cdot\nabla f-\frac1{p-1} f+f^p=0
  \quad\hbox{in }\mathbb{R}^N_+,\qquad f=0\quad\hbox{on }\partial\mathbb{R}^N_+.
\end{equation*}
Set~$\rho(y)=e^{-|y|^2/4}$. This problem has the equivalent divergence form
\begin{equation}\label{eq:2.4}
 \begin{cases}
  \displaystyle\operatorname{div}(\rho\nabla f)-\frac1{p-1}\rho f+\rho f^p=0
   & \text{in }\mathbb{R}^N_+,\\[5pt]
  f=0 & \text{on }\partial\mathbb{R}^N_+.
 \end{cases}
\end{equation}
We now prove a Liouville-type theorem for the profile equation~\eqref{eq:2.4}.

\begin{proposition}[Nonexistence of bounded nonnegative profiles in a half-space]
\label{Proposition:2.2}
For every~$p>1$, the only bounded nonnegative classical solution of~\eqref{eq:2.4} is~$f\equiv0$.
\end{proposition}

\begin{proof}[Proof]
Suppose that~$f\not\equiv0$. Equation~\eqref{eq:2.4} and the strong maximum principle imply that~$f>0$ in~$\mathbb{R}^N_+$. The function~$U$ defined by~\eqref{eq:2.3} is a nonnegative classical solution satisfying~\eqref{eq:2.2} with~$M=\|f\|_{L^\infty(\mathbb{R}^N_+)}$. Thus, Lemma~\ref{Lemma:2.1} gives~$z:=\partial_{y_N}f\geq0$. Since~$\partial_{y_N}(y\cdot\nabla f)=y\cdot\nabla z+z$, we have
\begin{equation}\label{eq:2.5}
 \Delta z - \frac12 y\cdot \nabla z-\left(\frac1{p-1}+\frac12\right)z+pf^{p-1}z=0.
\end{equation}
Applying the strong maximum principle again yields~$z>0$ in~$\mathbb{R}^N_+$. Otherwise, $z\equiv0$, and the Dirichlet boundary condition would imply~$f\equiv0$, a contradiction.

Let~$\psi\in H^1_0(\mathbb{R}^N_+)$ have compact support. We claim that
\begin{equation}\label{eq:2.6}
 \int_{\mathbb{R}^N_+}\left(pf^{p-1}-\frac1{p-1}-\frac12\right)\psi^2\rho\, dy 
 \leq\int_{\mathbb{R}^N_+}|\nabla\psi|^2\rho\, dy. 
\end{equation}
By density, it suffices to prove~\eqref{eq:2.6} for~$\psi\in C_c^\infty(\mathbb{R}^N_+)$. Since~$z>0$, we may multiply~\eqref{eq:2.5} by~$\psi^2\rho/z$. Integrating by parts over~$\mathbb{R}^N_+$ then gives
\begin{align*}
 &\int_{\mathbb{R}^N_+}\left(pf^{p-1}-\frac1{p-1}-\frac12\right)\psi^2\rho \, dy 
 =-\int_{\mathbb{R}^N_+}\frac{\psi^2}{z}\operatorname{div}(\rho\nabla z) \, dy 
 =\int_{\mathbb{R}^N_+}\nabla\!\left(\frac{\psi^2}{z}\right)\cdot\nabla z\,\rho \, dy \\
 &\qquad =\int_{\mathbb{R}^N_+}\left(\frac{2\psi}{z}\nabla\psi\cdot\nabla z-\frac{\psi^2}{z^2}|\nabla z|^2\right)\rho \, dy 
 =\int_{\mathbb{R}^N_+}|\nabla\psi|^2\rho\, dy 
       -\int_{\mathbb{R}^N_+}\left|\nabla\psi-\frac{\psi}{z}\nabla z\right|^2\rho \, dy,
\end{align*}
which proves~\eqref{eq:2.6}.

To bound~$\nabla f$, let~$\widetilde U$ be the odd extension of~$U$ in~$x_N$. Since~$U$ vanishes on~$x_N=0$, local parabolic regularity~\cite{LadySU1968}*{Chapter III, Theorem 12.1} implies that~$\widetilde U$ is a classical solution of
\begin{equation}\label{eq:2.7}
 \partial_t\widetilde U-\Delta\widetilde U=|\widetilde U|^{p-1}\widetilde U
 \quad\text{in }\mathbb{R}^N\times(-\infty,0).
\end{equation}
By~\eqref{eq:2.2}, both~$\widetilde U$ and the right-hand side are bounded on~$\mathbb R^N\times[-2,-1]$. For each~$x\in\mathbb R^N$, we apply the interior~$W^{2,1}_q$ estimate with~$q>N+2$ on~$B_1(x)\times(-2,-1]$ (see~\cite{LadySU1968}*{Chapter IV, \S10, (10.12)}). On~$B_{1/2}(x)\times[-3/2,-1]$, the parabolic Sobolev embedding~\cite{LadySU1968}*{Chapter II, Lemma 3.3} then bounds the parabolic H\"older norm of~$\widetilde U$ and the supremum of~$|\nabla\widetilde U|$ by a constant depending only on~$N,p,M$. Since~$f=U(\cdot,-1)$, we obtain~$\nabla f\in L^\infty(\mathbb R^N_+)$.
Thus, after multiplying~\eqref{eq:2.4} by~$f$ and integrating by parts over~$B_R(0)\cap\mathbb{R}^N_+$, we may let~$R\to\infty$ to obtain
\begin{equation}\label{eq:2.8}
 \int_{\mathbb{R}^N_+} f^{p+1}\rho\, dy
 =\int_{\mathbb{R}^N_+}|\nabla f|^2\rho\, dy+\frac1{p-1}\int_{\mathbb{R}^N_+}f^2\rho\, dy.
\end{equation}
On the other hand, for each~$R>0$ we apply~\eqref{eq:2.6} with~$\psi=\chi_R f$, where~$\chi_R$ is a smooth cutoff function satisfying~$0\leq\chi_R\leq1$, $\chi_R=1$ on~$B_R(0)$, $\chi_R=0$ outside~$B_{2R}(0)$, and~$|\nabla\chi_R|\leq2/R$. Since
\begin{equation*}
 |\nabla(\chi_R f)|^2
 =\chi_R^2|\nabla f|^2+2\chi_R f\,\nabla\chi_R\cdot\nabla f+f^2|\nabla\chi_R|^2
\end{equation*}
and
\begin{gather*}
 \left|\int_{\mathbb{R}^N_+}\chi_R f(\nabla\chi_R\cdot\nabla f)\rho\,dy\right|
 \leq\frac2R\left(\int_{\mathbb{R}^N_+}f^2\rho\,dy\right)^{1/2}
              \left(\int_{\mathbb{R}^N_+}|\nabla f|^2\rho\,dy\right)^{1/2},\\
 \int_{\mathbb{R}^N_+}|\nabla\chi_R|^2f^2\rho\,dy
 \leq\frac4{R^2}\int_{\mathbb{R}^N_+}f^2\rho\,dy,
\end{gather*}
letting~$R\to\infty$ gives
\begin{equation*}
 p\int_{\mathbb{R}^N_+}f^{p+1}\rho\, dy-\left(\frac1{p-1}+\frac12\right)\int_{\mathbb{R}^N_+}f^2\rho\, dy
 \leq\int_{\mathbb{R}^N_+}|\nabla f|^2\rho\, dy.
\end{equation*}
Combining this with~\eqref{eq:2.8} gives
\begin{equation*}
 (p-1)\int_{\mathbb{R}^N_+}f^{p+1}\rho\, dy\leq\frac12\int_{\mathbb{R}^N_+}f^2\rho\, dy.
\end{equation*}
Using~\eqref{eq:2.8} once more, we obtain
\begin{equation*}
 (p-1)\int_{\mathbb{R}^N_+}|\nabla f|^2\rho\, dy+\frac12\int_{\mathbb{R}^N_+}f^2\rho\, dy\leq0,
\end{equation*}
which contradicts~$f\not\equiv0$.
\end{proof}

We conclude this section by proving that every nonnegative type~I ancient solution in the half-space is trivial.

\begin{theorem}[Triviality of nonnegative type~$\mathrm{I}$ ancient solutions in a half-space]
\label{Theorem:2.3}
Let~$p>1$ and let~$U\geq0$ be a classical solution of~\eqref{eq:2.1}. Suppose that~\eqref{eq:2.2} holds for some constant~$M$ and all~$t<0$. Then~$U\equiv0$.
\end{theorem}

\begin{proof}[Proof]
Let~$\widetilde U$ be the odd extension of~$U$ across~$x_N=0$. For~$\lambda>0$, set
\begin{equation*}
 \widetilde U_\lambda(\xi,\tau)=\lambda^{\frac1{p-1}}\widetilde U(\sqrt\lambda\,\xi,\lambda\tau),
 \qquad -2\le\tau\le-\frac12.
\end{equation*}
Then~$\widetilde U_\lambda$ satisfies~\eqref{eq:2.7}, and~\eqref{eq:2.2} gives~$|\widetilde U_\lambda(\xi,\tau)|\le 2^{1/(p-1)}M$ for all~$\xi\in\mathbb R^N$ and~$-2\le\tau\le-1/2$. The argument in the proof of Proposition~\ref{Proposition:2.2} gives a parabolic H\"older bound for~$\widetilde U_\lambda$ on~$B_{1/2}(\xi)\times[-3/2,-1]$, uniform in~$\xi$ and~$\lambda$. Since~$z\mapsto |z|^{p-1}z$ is Lipschitz on the bounded range of~$\widetilde U_\lambda$, the right-hand side is uniformly H\"older continuous there as well. The interior Schauder estimate (see~\cite{LadySU1968}*{Chapter IV, \S10, (10.5)}) therefore gives
\begin{equation*}
 \bigl(|\nabla\widetilde U_\lambda|+|D^2\widetilde U_\lambda|+|\partial_\tau\widetilde U_\lambda|\bigr)(\xi,-1)\le C,
\end{equation*}
with~$C$ depending only on~$N,p,M$. Taking~$\lambda=-t$ and scaling back, we obtain
\begin{equation}\label{eq:2.9}
 \begin{aligned}
 \sqrt{-t}\,\|\nabla U(t)\|_{L^\infty(\mathbb R^N_+)}
 +(-t)\left(\|D^2U(t)\|_{L^\infty(\mathbb R^N_+)}+\|\partial_t U(t)\|_{L^\infty(\mathbb R^N_+)}\right)
 \leq C(-t)^{-\frac1{p-1}}
 \end{aligned}
\end{equation}
for all~$t<0$.

We now write the equation in similarity variables. Set
\[
 v(y,s)=(-t)^{\frac1{p-1}} U(x,t),
 \qquad y = \frac{x}{\sqrt{-t}}, 
 \qquad s = -\log (-t).
\]
Then~$v$ satisfies
\begin{equation}\label{eq:2.10}
 \begin{cases}
  \displaystyle\partial_s v=\Delta v-\frac12y\cdot\nabla v-\frac1{p-1} v+v^p
   & \text{in }\mathbb{R}^N_+\times\mathbb R,\\[5pt]
  v=0 & \text{on }\partial\mathbb{R}^N_+\times\mathbb R.
 \end{cases}
\end{equation}
Moreover,~\eqref{eq:2.9} gives
\begin{equation}\label{eq:2.11}
 |v|+|\nabla v|+|D^2v|\leq C,
 \qquad |\partial_s v(y,s)|\leq C(1+|y|)
 \quad\hbox{on }\mathbb{R}^N_+\times\mathbb R.
\end{equation}
By~\eqref{eq:2.11} and the integrability of~$\rho$, the energy
\[
 E(s):=\int_{\mathbb{R}^N_+}\left( \frac12|\nabla v|^2
       +\frac1{2(p-1)}v^2-\frac1{p+1}v^{p+1}\right) \rho\,dy
\]
is bounded above and below uniformly for~$s\in\mathbb R$. Multiplying~\eqref{eq:2.10} by~$(\partial_s v)\rho$ and integrating by parts, we obtain
\begin{equation}\label{eq:2.12}
 E(b)-E(a)=-\int_a^b\int_{\mathbb{R}^N_+}|\partial_s v|^2\rho\,dy\,ds
\end{equation}
for all~$a<b$.

Since~$E$ is bounded and nonincreasing, the limits
\begin{equation*}
 E_-:=\lim_{s\to-\infty}E(s),\qquad
 E_+:=\lim_{s\to+\infty}E(s)
\end{equation*}
are finite, and
\begin{equation}\label{eq:2.13}
 \int_{\mathbb R}\int_{\mathbb{R}^N_+}|\partial_s v|^2\rho\,dy\,ds=E_--E_+<\infty.
\end{equation}
Choose sequences~$s_j^+\to+\infty$ and~$s_j^-\to-\infty$. By~\eqref{eq:2.11} and local parabolic regularity for~\eqref{eq:2.10}~\cite{LadySU1968}*{Chapter IV, Theorem 10.1}, the time translates~$v(\cdot,s_j^{\pm}+\cdot)$ satisfy local Schauder estimates uniform in~$j$. Near the boundary, odd extension reduces these estimates to interior estimates. Passing to subsequences, we obtain functions~$v_\pm$ such that
\begin{equation*}
 v(\cdot,s_j^{\pm}+\cdot)\to v_\pm
 \quad\text{in }C^{1,0}_{\mathrm{loc}}\bigl(\overline{\mathbb{R}^N_+}\times(-1,1)\bigr).
\end{equation*}
For these same time translates, the finite dissipation in~\eqref{eq:2.13} and the positivity of~$\rho$ give
\begin{equation*}
 (\partial_s v)(\cdot,s_j^\pm+\cdot)\to 0
 \quad\text{in }L^2_{\mathrm{loc}}\bigl(\overline{\mathbb{R}^N_+}\times(-1,1)\bigr).
\end{equation*}
Thus, $v_\pm$ are independent of time and satisfy~\eqref{eq:2.4} in the sense of distributions. Local elliptic regularity~\cite{GilbaT1983}*{Theorem 9.19} then shows that they are classical solutions. These profiles are bounded and nonnegative and vanish on the boundary, so Proposition~\ref{Proposition:2.2} gives~$v_\pm\equiv0$. By~\eqref{eq:2.11} and Lebesgue's dominated convergence theorem, we obtain~$E(s_j^\pm)\to0$. Hence~$E_-=E_+=0$. The energy identity~\eqref{eq:2.12} therefore gives~$\partial_s v\equiv0$. Applying Proposition~\ref{Proposition:2.2} once more yields~$v\equiv0$, and hence~$U\equiv0$.
\end{proof}

\section{Proof of Theorem~\ref{Theorem:1.2}}\label{Section:3}

We may assume~$\partial\Omega\ne\varnothing$, since the boundary conclusion is immediate otherwise. We first derive~\eqref{eq:1.3} by applying Theorem~\ref{Theorem:2.3} to a limit of rescaled solutions.
By the boundedness of the initial data and~\eqref{eq:1.2}, there exists a constant~$C_*>0$ such that
\begin{equation}\label{eq:3.1}
 \norm{u(t)}_{L^\infty(\Omega)}\le C_*(T-t)^{-\frac1{p-1}},\qquad 0\le t<T.
\end{equation}
We use this choice of~$C_*$ throughout this section.

\begin{lemma}\label{Lemma:3.1}
Under the assumptions of Theorem~$\mathrm{\ref{Theorem:1.2}}$, \eqref{eq:1.3} holds for every~$R>0$.
\end{lemma}
\begin{proof}[Proof]
Fix~$R>0$ and let~$(x_j,t_j)\in\Omega\times(0,T)$ be any sequence with~$t_j\uparrow T$ and~$\dist(x_j,\partial\Omega)\le R\sqrt{T-t_j}$. We claim that
\begin{equation}
  \label{eq:3.2}
 (T-t_j)^{\frac1{p-1}+\frac12}|\nabla u(x_j,t_j)|\to0.
\end{equation}
Let~$a_j\in\partial\Omega$ be a nearest boundary point to~$x_j$, let~$Q_j$ be an orthogonal matrix mapping~$e_N$ to the inward unit normal at~$a_j$, and set~$d_j=\dist(x_j,\partial\Omega)$. Since~$x_j-a_j$ is normal to the boundary at~$a_j$ and points into~$\Omega$, we have~$x_j=a_j+d_jQ_je_N$ for all sufficiently large~$j$. Define the rescaled domains by
\begin{equation*}
 \Omega_j:=(T-t_j)^{-\frac12}Q_j^{\mathsf T}(\Omega-a_j),
\end{equation*}
and, for~$(y,s)\in\Omega_j\times(-T/(T-t_j),0)$, set
\begin{equation*}
 U_j(y,s):=(T-t_j)^{\frac1{p-1}}
 u(a_j+\sqrt{T-t_j}\,Q_jy,T+(T-t_j)s).
\end{equation*}
Then~$U_j$ satisfies
\begin{equation*}
  \begin{cases}
    \partial_s U_j = \Delta U_j + U_j^p &\mbox{in } \Omega_j \times (-T/(T-t_j),0), 
    \\ 
    U_j = 0 &\mbox{on } \partial\Omega_j \times (-T/(T-t_j),0). 
  \end{cases}
\end{equation*}
For every compact interval~$I\subset(-\infty,0)$, estimate~\eqref{eq:3.1} gives
\begin{equation}
  \label{eq:3.3}
 0\le U_j(y,s)\le C_*(-s)^{-\frac1{p-1}},
 \qquad (y,s)\in\Omega_j\times I,
\end{equation}
for all sufficiently large~$j$.

Let~$g_j$ be the boundary graph in tangent coordinates at~$a_j$, with~$g_j(0)=0$ and~$\nabla g_j(0)=0$. Uniform $C^2$ regularity gives a common chart radius and a bound on~$\|D^2g_j\|_\infty$ independent of~$a_j$. Set~$r_j=\sqrt{T-t_j}$. On each fixed ball about the origin, for all sufficiently large~$j$, $\Omega_j$ lies above the graph of~$h_j(y')=r_j^{-1}g_j(r_j y')$. Since~$D^2h_j(y')=r_j D^2g_j(r_j y')$ and~$r_j\to0$, we have~$h_j\to0$ in~$C^2_{\mathrm{loc}}(\mathbb R^{N-1})$.
Defining
\[
\Phi_j(y',y_N):=(y',y_N+h_j(y')), 
\]
we can view the functions~$U_j(\Phi_j(y),s)$ on any fixed compact subset of~$\overline{\mathbb R^N_+}\times(-\infty,0)$ for all sufficiently large~$j$. In view of~\eqref{eq:3.3}, we can extract a subsequence such that
\begin{equation}
  \label{eq:3.4}
 U_j(\Phi_j(\cdot),\cdot)\to U\quad \text{in }C^{1,0}_{\mathrm{loc}}\bigl(\overline{\mathbb R^N_+}\times(-\infty,0)\bigr)\cap C^{2,1}_{\mathrm{loc}}\bigl(\mathbb R^N_+\times(-\infty,0)\bigr).
\end{equation}
For interior convergence we use the estimates from the proofs of Proposition~\ref{Proposition:2.2} and Theorem~\ref{Theorem:2.3}. For convergence up to the boundary we use the local Dirichlet~$W^{2,1}_q$ estimate with~$q>N+2$ and the parabolic Sobolev embedding (see~\cite{LadySU1968}*{Chapter IV, \S10, (10.12), and Chapter II, Lemma 3.3}).
Since~$\Phi_j\to\mathrm{id}$ in~$C^2_{\mathrm{loc}}$, any limit~$U$ in~\eqref{eq:3.4} is a nonnegative classical solution of~\eqref{eq:2.1}. After passing to the limit in~\eqref{eq:3.3}, we obtain the type~I bound~\eqref{eq:2.2} with~$M=C_*$ for all~$s<0$, since~$I$ is arbitrary and~$C_*$ is independent of~$I$. By Theorem~\ref{Theorem:2.3}, the only possible limit is~$U\equiv0$, so~\eqref{eq:3.4} holds for the full sequence.

To evaluate the rescaled gradient at the points corresponding to~$x_j$, set
\begin{equation*}
 y_j=(T-t_j)^{-\frac{1}{2}}Q_j^{\mathsf T}(x_j-a_j)
     =\frac{d_j}{\sqrt{T-t_j}}e_N.
\end{equation*}
By definition, $a_j+\sqrt{T-t_j}\,Q_jy_j=x_j$, and~$d_j\le R\sqrt{T-t_j}$ implies~$|y_j|\le R$. 
Since $y_j$ lies on the $y_N$-axis,
$h_j(0)=0$, and $\nabla h_j(0)=0$, we have $\Phi_j(y_j)=y_j$ and $D\Phi_j(y_j)=I_N$.
Hence, the chain rule and~\eqref{eq:3.4}, together with~$U\equiv0$, give
\begin{equation*}
 (T-t_j)^{\frac1{p-1}+\frac12}|\nabla u(x_j,t_j)|
 =|\nabla_y U_j(y_j,-1)|\to0.
\end{equation*}
This proves~\eqref{eq:3.2} and hence~\eqref{eq:1.3}.
\end{proof}

To exclude boundary blow-up, we use the following proposition. It follows from~\cite{FI2014}*{Proposition 2.1} by taking~$\Omega'=\Omega$, $\widetilde\varphi_\epsilon=\varphi_\epsilon$, $\eta=3\kappa/4$, and~$\delta=\kappa/2$, where~$\kappa=(p-1)^{-1/(p-1)}$ is the constant defined in Section~\ref{Section:1}. 
% The constants~$\sigma$ and~$\epsilon_0$ can be chosen to depend only on~$N,p,C_*,K$.

\begin{proposition}\label{Proposition:3.2}
Let~$\Omega$ be a domain in~$\R^N$, $N\ge1$, and fix~$p>1$ and~$C_*,K>0$. There exist constants~$\sigma,\epsilon_0>0$ with the following property. For each~$0<\epsilon<\epsilon_0$, let~$u_\epsilon\ge0$ be a solution of
\begin{equation}\label{eq:3.5}
 \begin{cases}
  \partial_s u_\epsilon=\epsilon\Delta u_\epsilon+u_\epsilon^p & \text{in }\Omega\times(0,1),\\
  u_\epsilon=0 & \text{on }\partial\Omega\times(0,1)\text{ if }\partial\Omega\ne\varnothing,
 \end{cases}
\end{equation}
with blow-up time~$1$. Assume that
\begin{equation}
  \label{eq:3.6}
  \sup_{0<\epsilon<\epsilon_0}\sup_{0<s<1} (1-s)^{\frac1{p-1}}\|u_\epsilon(s)\|_{L^\infty(\Omega)}\le C_*
\end{equation}
holds. If~$\varphi_\epsilon\in W^{1,\infty}(\Omega)\cap C(\overline\Omega)$ satisfies
\[
 0\le u_\epsilon(\cdot,0)\le\varphi_\epsilon\le K,\quad
 \varphi_\epsilon<\kappa/4\quad \text{on }\partial\Omega\text{ if }\partial\Omega\ne\varnothing,\quad
 \sqrt\epsilon\, \norm{\nabla\varphi_\epsilon}_{L^\infty(\Omega)}\le\sigma, 
\]
then
\begin{equation*}
 \B(u_\epsilon)\subset\{x\in\overline\Omega\colon \varphi_\epsilon(x)\ge\kappa/2\}
\end{equation*}
for all~$0<\epsilon<\epsilon_0$.
\end{proposition}

\begin{proof}[Proof of Theorem~$\mathrm{\ref{Theorem:1.2}}$]
Choose~$K>\max\{C_*,\kappa\}$, and let~$\sigma,\epsilon_0>0$ be the corresponding constants from Proposition~\ref{Proposition:3.2}. Decreasing~$\epsilon_0$ if necessary, we may assume that~$0<\epsilon_0<T$. For~$0<\epsilon<\epsilon_0$, define
\begin{equation}\label{eq:3.7}
 u_\epsilon(x,s)=\epsilon^{\frac1{p-1}} u(x,T-\epsilon+\epsilon s),\qquad 0\le s<1. 
\end{equation}
Then~$u_\epsilon$ solves~\eqref{eq:3.5}, has blow-up time~$1$, and satisfies~$\B(u_\epsilon)=\B(u)$. Moreover, estimate~\eqref{eq:3.1} implies~\eqref{eq:3.6}. 
Set $R:=K/\sigma$ 
and define
\begin{equation}\label{eq:3.8}
 \varphi_\epsilon(x)=\min\left\{K,\frac{\sigma\dist(x,\partial\Omega)}{\sqrt\epsilon}\right\}
 =\begin{cases}
   \displaystyle\frac{\sigma\dist(x,\partial\Omega)}{\sqrt\epsilon}
     & \text{if }\dist(x,\partial\Omega)\le R\sqrt\epsilon,\\[5pt]
   K & \text{if }\dist(x,\partial\Omega)\ge R\sqrt\epsilon, 
 \end{cases}
\end{equation}
for~$x\in\overline\Omega$. Since the distance function is Lipschitz continuous with Lipschitz constant~$1$, we have~$\varphi_\epsilon\in W^{1,\infty}(\Omega)\cap C(\overline\Omega)$. Moreover, we have~$\varphi_\epsilon=0<\kappa/4$ on~$\partial\Omega$, $0\le\varphi_\epsilon\le K$, and~$\sqrt\epsilon\,\norm{\nabla\varphi_\epsilon}_{L^\infty(\Omega)}\le\sigma$. We claim that~$u_\epsilon(x,0)\le\varphi_\epsilon(x)$ for all~$x\in\Omega$ and all sufficiently small~$\epsilon>0$.

To prove the claim, first apply the gradient estimate~\eqref{eq:1.3} to obtain~$\epsilon_1\in(0,\epsilon_0)$ such that, for~$0<\epsilon<\epsilon_1$,
\begin{equation*}
 \sqrt\epsilon\sup_{\dist(x,\partial\Omega)\le R\sqrt\epsilon}|\nabla u_\epsilon(x,0)|\le\sigma.
\end{equation*}
If~$\dist(x,\partial\Omega)\le R\sqrt\epsilon$, choose a nearest boundary point~$a\in\partial\Omega$ to~$x$. The line segment from~$a$ to~$x$ is contained in~$\{y\in\overline\Omega\colon \dist(y,\partial\Omega)\le R\sqrt\epsilon\}$. Since~$u_\epsilon(a,0)=0$, integration along this segment, together with~\eqref{eq:3.8}, yields
\begin{equation*}
 u_\epsilon(x,0)\le\frac{\sigma|x-a|}{\sqrt\epsilon}
 =\frac{\sigma\dist(x,\partial\Omega)}{\sqrt\epsilon}=\varphi_\epsilon(x).
\end{equation*}
For points with~$\dist(x,\partial\Omega)\ge R\sqrt\epsilon$, the type~I estimate~\eqref{eq:3.6} and~\eqref{eq:3.8} give~$u_\epsilon(x,0)\le C_*<K=\varphi_\epsilon(x)$. Together, the two estimates give~$0\le u_\epsilon(\cdot,0)\le\varphi_\epsilon$ in~$\Omega$. Fix~$\epsilon$ such that
\begin{equation*}
 0<\epsilon<\min\{T,\epsilon_0,\epsilon_1\}.
\end{equation*}
Applying Proposition~\ref{Proposition:3.2} to the solution defined by~\eqref{eq:3.7}, we obtain
\begin{equation*}
 \B(u)=\B(u_\epsilon)
 \subset\{x\in\overline\Omega\colon \varphi_\epsilon(x)\ge\kappa/2\}
 =\left\{x\in\overline\Omega\colon \dist(x,\partial\Omega)\ge\frac{\kappa\sqrt\epsilon}{2\sigma}\right\}.
\end{equation*}
Thus~$\B(u)\cap\partial\Omega=\varnothing$.
\end{proof}

% \section*{Data availability}
% No datasets were generated or analysed during this study.

\section*{Use of AI}
The authors used ChatGPT and Codex (OpenAI) to assist with the organization and editing of the manuscript and to check the mathematical arguments for errors. The authors reviewed and verified all content, including the mathematical statements and proofs, and take full responsibility for the final manuscript.

\section*{Acknowledgements}
This work was partially supported by JSPS KAKENHI (grant numbers: 23K03179 and 25H00591).

\end{document}